\documentclass{amsart}

\usepackage{amsmath,amssymb,cite}
\usepackage[colorlinks=true,citecolor=blue,linkcolor=blue,urlcolor=blue]{hyperref}

\newcommand{\cal}{\mathcal}

\newtheorem{formula}{}[section]
\newtheorem{definition}[formula]{Definition}
\newtheorem{corollary}[formula]{Corollary}
\newtheorem{remark}[formula]{Remark}
\newtheorem{lemma}[formula]{Lemma}
\newtheorem{theorem}[formula]{Theorem}
\newtheorem*{claim}{Claim}

\def\thrm{\begin{theorem}}
\def\thrml#1{\begin{theorem}\label{#1}}
\def\ethrm{\end{theorem}}
\def\rmrk{\begin{remark}}
\def\rmrkl#1{\begin{remark}\label{#1}}
\def\ermrk{\end{remark}}
\def\dfntn{\begin{definition}}
\def\dfntnl#1{\begin{definition}\label{#1}}
\def\edfntn{\end{definition}}
\def\nmrt{\begin{enumerate}}
\def\enmrt{\end{enumerate}}
\def\tm#1{\item[{\rm (#1)}]}
\def\qtnl#1{\begin{equation}\label{#1}}
\def\eqtn{\end{equation}}
\def\lmm{\begin{lemma}}
\def\lmml#1{\begin{lemma}\label{#1}}
\def\elmm{\end{lemma}}
\def\crllr{\begin{corollary}}
\def\crllrl#1{\begin{corollary}\label{#1}}
\def\ecrllr{\end{corollary}}
\def\css{\begin{cases}}
\def\ecss{\end{cases}}
\def\prf{\begin{proof}}
\def\eprf{\end{proof}}
\def\clm{\begin{claim}}
\def\eclm{\end{claim}}

\def\C{{\cal C}}

\def\mE{{\mathbb E}}
\def\mF{{\mathbb F}}
\def\mK{{\mathbb K}}

\def\fK{{\mathfrak K}}

\DeclareMathOperator{\F}{\mathbb{F}}

\DeclareMathOperator{\aut}{Aut}
\DeclareMathOperator{\alt}{Alt}

\DeclareMathOperator{\AGaL}{A{\rm \Gamma}L}

\DeclareMathOperator{\Char}{char}

\DeclareMathOperator{\GaL}{{\rm \Gamma}L}

\DeclareMathOperator{\GL}{GL}

\DeclareMathOperator{\poly}{poly}

\DeclareMathOperator{\PSL}{PSL}
\DeclareMathOperator{\PGL}{PGL}
\DeclareMathOperator{\PGaL}{P\Gamma L}
\DeclareMathOperator{\Sp}{Sp}

\DeclareMathOperator{\SL}{SL}

\DeclareMathOperator{\soc}{Soc}

\DeclareMathOperator{\sym}{Sym}

\def\qaq{\quad\text{and}\quad}

\def\ov{\overline}

\begin{document}

\title{Computing the closure of a permutation group}
\author{}
\address{}
\author{Ilia Ponomarenko}
\address{St.~Petersburg Department of Steklov Mathematical Institute, Russia}
\email{inp@pdmi.ras.ru}

\author{Andrey V. Vasil'ev}
\address{Novosibirsk State University, Novosibirsk 630090, Russia}
\address{Sobolev Institute of Mathematics, Novosibirsk 630090, Russia}
\email{vasand@math.nsc.ru}

\date{}

\begin{abstract}
Let $G$ be a permutation group of degree $n$ on a set $\Omega$, and let~$k$ be a positive integer.  The $k$-closure of $G$ is the largest permutation group on $ \Omega $ having the same orbits in the induced action on the Cartesian power~$ \Omega^k $ as~$ G$. We prove that, for fixed $k\geq 4$, the $k$-closure of $G$ can be found in time polynomial in $n^d$ if $G$ has no section isomorphic to the alternating group~$\alt(d)$.
\medskip\medskip

\smallskip


\end{abstract}

\maketitle

\section{Introduction}\label{s:intro}

One way to study a permutation group is to compare its orbits on tuples of different lengths. Let $G\leq\sym(\Omega)$ be a permutation group on a finite set $\Omega$, and let $k$ be a positive integer. Two permutation groups on $\Omega$ are said to be \emph{$k$-equivalent} if their componentwise actions on $\Omega^k$ have the same orbits. The largest subgroup of $\sym(\Omega)$ that is $k$-equivalent to $G$ is called the \emph{$k$-closure} of $G$ and is denoted by~$G^{(k)}$. When $G=G^{(k)}$, we say that $G$ is \emph{$k$-closed}.

Wielandt developed this approach in the 1960s~\cite{Wielandt1969}, building on Schur's work~\cite{Sch1933}. In terms of invariant relations, $G^{(k)}$ consists of the permutations of $\Omega$ that preserve every $G$-invariant $k$-ary relation. Increasing $k$ can only shrink the closure, and eventually the chain reaches $G$ itself. More precisely,
\qtnl{030426a}
\sym(\Omega)\ge G^{(1)}\ge G^{(2)}\ge\cdots \ge G^{(k)}=G^{(k+1)}=\cdots = G
\eqtn
for some positive integer~$k$, which can be taken less than $|\Omega|$ if $|\Omega|>1$.

The orbits on tuples can reveal structural properties even before the chain reaches~$G$. For example, Wielandt showed how they can be used to determine whether a group is abelian or primitive. Later work examined the relationship between the socle of a primitive group and that of its closure~\cite{LPS1988,PS1992}, with further results on the closures of primitive affine groups in~\cite{XuGLP2011}. A related question is whether a group is $k$-closed in every faithful permutation representation. Groups with this property are called totally $k$-closed. The case $k=2$ has received particular attention~\cite{ArezIPT2024}.

Parallel to the structural theory, an algorithmic approach has been developed. The central computational problem here can be formulated as follows.\medskip

{\bf The $k$-closure problem:} \emph{ for  a permutation group $G$ given by generators, construct generators of its $k$-closure~$G^{(k)}$.}\medskip

The case $k=2$, studied in~\cite{P1994,EvdokimovP2001}, is closely related to graph isomorphism. Indeed, the $2$-closure of a permutation group is the automorphism group of the directed graph on $\Omega$ whose ordered pairs are colored by the $2$-orbits. Since computing a graph automorphism group is polynomially equivalent to graph isomorphism, Babai's algorithm~\cite{B2015} gives a quasipolynomial-time algorithm for finding $2$-closures. For any fixed $k$, the same argument applies after encoding the coloring of $\Omega^k$ by the $k$-orbits as a colored incidence graph of size polynomial in $|\Omega|^k$, with the coordinate positions distinguished.

Polynomial-time algorithms for computing $k$-closures have been obtained for several natural classes of permutation groups. This has been done for $3/2$-transitive groups \cite{VCh2019}, rank~$3$ groups \cite{Skr2023}, nilpotent groups \cite{P1994}, odd order groups \cite{EvdokimovP2001}, and supersolvable groups \cite{PV2020} provided $k=2$, and for solvable groups for any fixed $k \ge 3$ \cite{PonomarenkoV2024}.

A recurring theme in these works is the problem of identifying conditions ensuring that a class of groups is closed under taking $k$-closures (starting from a suitable~$k$). Wielandt proved in \cite{Wielandt1969} that if $k\geq2$, then the $k$-closure of an abelian group is abelian and the $k$-closure of an odd order group is of odd order. The solvability of the $k$-closure of a solvable group for $k\geq3$ was established in \cite{BPVV2021}. Note that the latter statement fails for $k=2$: there exist $2$-transitive solvable groups, while the $k$-closure of any $k$-transitive group is clearly equal to the whole symmetric group.

A group is \emph{$\alt(d)$-free} if it has no section isomorphic to $\alt(d)$; we also say that the group does not involve $\alt(d)$. Let $\fK_{n,d}$ be the class of $\alt(d)$-free permutation groups of degree at most~$n$. For $d\geq25$ and $k\geq4$, this class is closed under $k$-closure by Corollary~\ref{cor:alt-free-closures}, originally \cite[Corollary~1.2]{PSV2024}. In Appendix~\ref{app:PSV2024}, we complete the proof of~\cite[Theorem~1.1]{PSV2024}, restated as Theorem~\ref{thm:complete-classes}.

The importance of  the class $\fK_{n,d}$ goes back to papers \cite{BabaL1983,BCP1982}. Many computational permutation group problems can be solved in time $\poly(n^d)$ whenever the input groups belong to~$\fK_{n,d}$, see, e.g.,~\cite[Section~6]{Luks1993}; here we say that a problem is solved in time $\poly(n^d)$ if there is an algorithm running in time $O(n^{cd})$ for some constant $c>0$. Furthermore, most of the algorithmic results mentioned above, including the main result of this paper, are based on a modification of the algorithm in~\cite{BabaL1983}, called here the Babai-Luks algorithm.\medskip

{\bf The Babai--Luks algorithm.} Given $G,H\leq\sym(\Omega)$ with $H\in\fK_{n,d}$, we color the tuples in $\Omega^k$ by their $G$-orbits. The stabilizer of this coloring under the componentwise action of $H$ is $H\cap G^{(k)}$. By the method of~\cite[Section~6]{Luks1993}, this stabilizer can be found in time $(n^k)^{O(d)}$, using the order bound~\eqref{080125a} for the primitive actions on blocks that arise in the recursion.
\medskip

In the present paper, we solve for $k\ge 4$ the following problem (cf.~\cite[Subsection~5.4]{PSV2024}): construct the $k$-closure of a given group in the class $\fK_{n,d}$ in time~$\poly(n)$ for fixed~$k$ and~$d$. The algorithm takes membership in $\fK_{n,d}$ as a hypothesis. For $d\geq25$, a sufficient condition for membership is that every composition factor be cyclic of prime order, sporadic, of exceptional Lie type, classical of natural dimension less than $d-2$, or alternating of degree less than $d$ (see~\cite[Proposition~2.7 and Subsection~5.3]{PSV2024}). This condition can be checked in time $\poly(n)$ by computing the composition factors and their isomorphism types~\cite{Luks1987,KantL1990}.

Our main result is formulated as follows.

\thrml{080326a}
Let  $k\ge 4$ be a fixed integer. The $k$-closure of a permutation group of degree $n$ not involving $\alt(d)$ can be found in time $\poly(n^d)$.
\ethrm

\rmrkl{060626a}
In fact, the algorithm runs in time $\poly(n^{kd})$, see the proof of Theorem~{\em\ref{080326a}} in Section~{\em\ref{s:main}}.
\ermrk

\rmrkl{110425b}
If $d_1\leq d_2$, then $\fK_{n,d_1}\subseteq\fK_{n,d_2}$. Thus we may replace $d$ by $\max\{d,c\}$ for any absolute constant $c$, since $\poly(n^{\max\{d,c\}})=\poly(n^d)$.
\ermrk

We outline the proof of the main theorem. Assume that $d\geq25$, and let $G\in\fK_{n,d}$ be a permutation group on a set $\Omega$ of size $n$, given by generators. We follow the recursive reduction of~\cite[Theorem~3.1]{PonomarenkoV2024}. 

If $n>1$ and $G$ is not primitive basic, Lemma~\ref{020325a} embeds $G$ into a product of groups of smaller degree. The same product of their $k$-closures gives a group $H\ge G^{(k)}$. 
Thus the  relative $k$-closure  of $G$ in $H$ is equal to $G^{(k)}$. We find this relative $k$-closure by applying the Babai--Luks algorithm to~$G$ and $H$; the fact that $H\in\fK_{n,d}$ follows from Corollary~\ref{cor:alt-free-closures}. For the running-time estimate we use the order bound
\qtnl{080125a}
|H|=\poly(n^d) \text{ for every primitive }H\in\fK_{n,d}.
\eqtn
This bound follows from the linear bound in $d$ on the base size of a primitive $\alt(d)$-free group~\cite[Theorem~1.4]{LS1999}.

If $G$ is  a primitive basic non-affine group, Lemma~\ref{290624d} either identifies $G^{(k)}$ with~$G$ using a base-size bound or computes $G^{(k)}$ by testing the elements of an overgroup of order $\poly(n^d)$ on the $k$-orbits of $G$.

Finally, suppose that $G$ is a nonsolvable primitive basic affine group. Since $G$ and $G^{(k)}$ have the same translation subgroup, it suffices to find the stabilizer of a point in $G^{(k)}$. To find a group containing this stabilizer, we consider the two cases of Theorem~\ref{140226b}. In the tensor case, both factors are fixed, and we construct the overgroup using the recursively computed $k$-closures of the two affine groups on the factors. In the second case, Theorem~\ref{150126b} gives an overgroup of order $\poly(n^d)$. In either case, the required stabilizer is the relative $(k-1)$-closure of the point stabilizer in $G$ within the overgroup obtained.

This completes the outline of the proof. Two complexity questions remain open. For fixed $k\geq4$, Theorem~\ref{080326a} gives an algorithm for groups in $\fK_{n,d}$ with running time polynomial in $n^d$. It is unknown whether, for some fixed $k$, the $k$-closure of an arbitrary permutation group can be found in polynomial time. For $k=2$, no polynomial-time algorithm is known even for solvable groups. The $2$-closure of a solvable group need not be solvable. The algorithm of~\cite{PV2020} handles supersolvable groups despite this difficulty, but it is unclear whether the method extends to all solvable groups.

\section{Preliminaries}\label{s:basics}

\subsection{Permutation groups}\label{010526a}
Our notation for permutation groups is standard and largely follows that of~\cite{DixM1996}. We use the notation and results on $k$-closures from~\cite{PSV2024}. Recall that for every permutation group $G$ we have:
\qtnl{030626t}
G\le G^{(k)},\quad (G^{(k)})^{(k)}=G^{(k)}, \quad G\le H\ \Rightarrow\ G^{(k)}\le H^{(k)}.
\eqtn

Recall that a base of a permutation group is a subset whose pointwise stabilizer is
trivial. The lemma below follows from~\cite[Theorem~5.12]{Wielandt1969}.

\lmml{090126b}
A permutation group having a base of size at most~$k$ is $(k+1)$-closed.
\elmm

By definition, the $k$-closure of a permutation group $G$ on a set $\Omega$ is the largest subgroup of $\sym(\Omega)$ with the same set of $k$-orbits as $G$. Let $G$ be a subgroup of $H\leqslant\sym(\Omega)$. The {\em relative $k$-closure of $G$} with respect to~$H$ is the largest subgroup $K\le H$ with the same set of $k$-orbits on $\Omega$ as~$G$ (see, e.g., \cite{PV2020}). In other words, $K=H\cap G^{(k)}$.

\subsection{Algorithms for permutation groups}\label{ss:permutation-algorithms}
Throughout the paper, we assume that permutation groups $G$ are given by generating sets of size polynomial in the degree of $G$. The standard algorithms for permutation groups  can be found in  \cite[Section~3]{Sere2002} and \cite{Luks1993}. For example, in time $\poly(n)$, one can test whether the group~$G$ is transitive, primitive, solvable, simple, almost simple, etc. Within the same time, one can find point stabilizers, composition factors, and the socle of $G$, as well as its centralizer in the corresponding symmetric group. The elements of $G$ can be listed in time polynomial in $n$ and $|G|$. For $k\geq1$, the orbits of $G$ on $\Omega^k$ can be computed in time $\poly(n^k)$ using the generators. Within the same time, one can test whether a given permutation preserves each of these orbits.

When the elements of a group  $G$ can be listed, we may form its multiplication table and work in time polynomial in $|G|$ and the input size. From the table, one can find the subgroup generated by a given set, compute derived subgroups and normal closures, and form quotients by given normal subgroups. A generating tuple of bounded length can be found by inspecting all tuples of that length. Given such a generating tuple, the automorphisms can be found by inspecting the possible images of its entries. When the group is given with an action, we retain that action for computations with orbits and stabilizers.

For solvable groups we use the following theorem.

\thrml{080526a}{\em\cite[Theorem~1.1]{PonomarenkoV2024}}
For $k\geq3$, the $k$-closure of a solvable permutation group of degree $n$ can be found in time $\poly(n^k)$.
\ethrm

\subsection{Linear groups}\label{100526a}

Let $G \le \sym(\Omega)$ be a permutation group normalizing a regular elementary abelian $p$-subgroup $V\leq\sym(\Omega)$. Then $|\Omega|=|V|=p^f$ for some integer $f \ge 1$. We identify $\Omega$ with $V$ and regard $V$ as the additive group of the $f$-dimensional vector space over the prime field $\mF_p$. If $G$ intersects $V$ trivially, then the conjugation action of $G$ on~$V$ induces a faithful embedding $G \le \GL(V)$.

Suppose that $G\leq\GL_f(p)$ normalizes a subfield $\mF=\mF_q$ of $\operatorname{End}_{\mF_p}(V)$, given by its multiplicative group $\mF^\times$. Then $V$ is an $a$-dimensional vector space over $\mF$, where $q^a=|V|$, and $G\leq\GaL_a(q)$. Conjugation on $\mF$ gives the homomorphism induced by the action on the field $\mu:G\to\aut(\mF)$. In time $\poly(n)$, one can find a primitive element of $\mF$ and construct an $\mF$-basis of $V$. In this basis each given $g\in G$ is represented by a matrix over $\mF$ and the automorphism $\mu(g)$, which is determined by conjugating the primitive element by $g$. The kernel of $\mu$ is the linear part $G\cap\GL_a(q)$.

We will use the following theorem to find normalizers. An idea of its proof was suggested to the authors by S.~Skresanov. 

\thrml{271124a}
Let $V$ be a finite-dimensional vector space over  a finite field, let $G$ be an absolutely irreducible subgroup of $\GL(V)$, and let $A=C_{\aut(G)}(Z(G))$ be the centralizer of the center $Z(G)$ of $G$ in $\aut(G)$.
Given the elements of~$G$ and~$A$, one can list the elements of the normalizer $N=N_{\GL(V)}(G)$ of $G$ in $\GL(V)$ in time polynomial in~$|V|$, $|G|$, and~$|A|$.
\ethrm
\prf
Let  $\rho:N\to\aut(G)$ be the homomorphism induced by conjugation in~$N$. Clearly,  $\ker(\rho)=C_{\GL(V)}(G):=C$. Since $G$ is absolutely irreducible, $C$ consists of scalar matrices of $\GL(V)$ and hence can be found by inspecting the center of~$\GL(V)$ in time polynomial in~$|V|$. Furthermore, $Z(G)\leq C$, so $\rho(N)\leq A$.

Fix a nonzero vector $v\in V$. For each $u\in v^G$, one can find by exhaustive search in time polynomial in $|G|$ an element $g_u\in G$ such that $v^{g_u}=u$. Since the group~$G$ is irreducible, the set $v^G$ contains a basis $U$ of the vector space~$V$. For all $\sigma\in A$ and $w\in V$, we define a linear transformation  $h(\sigma,w)$ of~$V$ by the formula
$$
u^{h(\sigma,w)}=w^{(g_u)^\sigma}\text{ for all } u\in U.
$$
Now let $g\in N$. Put  $\sigma=\rho(g)$ and $w=v^g$. Then for each $u\in U$, we have
$$
u^g=v^{g_ug}=v^{gg^{-1}g_ug}=(v^g)^{g^{-1}g_ug}=w^{(g_u)^\sigma}=u^{h(\sigma,w)}.
$$
Of the at most $|V|\cdot|A|$ candidates $h=h(\sigma,w)$, retain those that are invertible and satisfy $h^{-1}xh=x^\sigma$ on a generating set of $G$. Every element so obtained belongs to $N$. Conversely, every $g\in N$ is obtained by taking $\sigma=\rho(g)$ and $w=v^g$. The overall running time is polynomial in $|V|$, $|G|$, and $|A|$.
\eprf

\section{Preliminaries: affine groups}\label{s:preaffine}
\subsection{Affine closures and Aschbacher classes}\label{ss:affine-closures}

Recall that a permutation group~$G$ on $\Omega$ is said to be  \emph{affine} if it contains a normal elementary abelian subgroup $V$ acting regularly on~$\Omega$. In that case, $\Omega$ can be identified with $V$ as in Section~\ref{100526a}, and $G$ decomposes into a semidirect product $G= V\rtimes G_0$, where $G_0\leq\GL(V)$ is the zero stabilizer. The following lemma describes the $k$-closure of a primitive affine group for $k\geq4$.

\lmml{280425a}
Let $V$ be a vector space over a prime field, and let $G=V\rtimes G_0$ be a primitive affine permutation group with socle~$V$ and the zero stabilizer $G_0 \leq \GL(V)$. Suppose that $k\geq4$. Then the $k$-closure $\ov{G}=G^{(k)}$ is also an affine group with socle~$V$, i.e.\ $\ov{G} = V \rtimes \ov{G}_0$, and $\ov{G}_0 = {G_0}^{(k-1)}\cap\GL(V)$.
\elmm

\prf
Follows from \cite[Lemma~4.1]{PS1992} and \cite[Lemma~2.5]{PSV2024}.
\eprf

Let $V=V(a,q)$ over $\mF=\mF_q$, where $q=p^e$, and let $\mu:\GaL_a(q)\to\aut(\mF)$ denote the homomorphism induced by the action on the field.

\lmml{280425b}
Let $G$ and $H$ be $2$-equivalent subgroups of $\GL_f(p)$ in their natural action on $V(f,p)$. Suppose that 
$$
G\leq\GaL_a(q)\leq\GL_f(p)
$$ 
for $a\mid f$ and $q=p^{f/a}$. Then $H\leq\GaL_a(q)$ and $\mu(G)=\mu(H)$. In particular, if $G\leq\GL_a(q)$, then $H\leq\GL_a(q)$.
\elmm

\prf
The inclusion $H\leq\GaL_a(q)$ follows from \cite[Lemma~2.9]{PSV2024}. Choose $v\neq0$ in $V$ and $\lambda\in\mF$ generating $\mF$ over $\mF_p$. For every $h\in H$ there exists $g\in G$ with $(v,\lambda v)^h=(v,\lambda v)^g$. Since $v^h=v^g\neq0$, this gives $\lambda^{\mu(h)}=\lambda^{\mu(g)}$, and hence $\mu(h)=\mu(g)$. Interchanging $G$ and $H$, we obtain $\mu(G)=\mu(H)$. The last assertion follows from $\ker(\mu)=\GL_a(q)$.
\eprf

For a primitive affine group $G=V\rtimes G_0$ with $G_0\leq\GaL_a(q)$ and $k\geq4$, Lemmas~\ref{280425a} and~\ref{280425b} give
\[
\ov G=V\rtimes\ov G_0,\qquad
\ov G_0=G_0^{(k-1)}\cap\GaL_a(q),\qquad \mu(\ov G_0)=\mu(G_0).
\]
Here the $(k-1)$-orbits of $G_0$ and $\ov G_0$ correspond to the $k$-orbits of $G$ and $\ov G$ via tuples with first entry zero.

For a subgroup $G\leq\GaL(V)$, if $C\in G$ is such that $\mu(C)$ generates $\mu(G)$, then $G=\langle G\cap\GL(V),C\rangle$, where $\GL(V)$ is taken over $\mF$.

We will apply Aschbacher's classification of subgroups of  $\GaL_a(q)$~\cite{A1984} and the result of Xu, Giudici, Li and Praeger~\cite{XuGLP2011}, which states that Aschbacher's classes in $\GaL_a(q)$ are preserved by $k$-closures for a suitably chosen $k$ depending on the class.

As in~\cite{PSV2024}, we use the notation for the Aschbacher classes from~\cite{XuGLP2011}. Thus a subgroup of $\GaL_a(q)$ not containing
$\SL_a(q)$ lies in one of the following nine classes $\C_1, \dots, \C_9$.
\smallskip

$\C_1$: Groups preserving a nontrivial proper subspace.

$\C_2$: Groups acting imprimitively on the vector space.

$\C_3$: Groups preserving the structure of an extension field.

$\C_4$: Groups preserving a nontrivial decomposition of the vector space into the tensor product of two spaces of unequal dimensions.

$\C_5$: Groups preserving the structure of a proper subfield.

$\C_6$: Groups normalizing a subgroup of symplectic type.

$\C_7$: Groups preserving a nontrivial decomposition of the vector space into the tensor product of several spaces of equal dimensions.

$\C_8$: Groups preserving a nondegenerate alternating, hermitian or quadratic form. We will use notation $\C_{\Sp}$, $\C_{\mathrm U}$ and $\C_{\mathrm O}$,
respectively, depending on the form preserved.

$\C_9$: Groups which are not contained in any of $\C_1, \dots, \C_8$. Their images in $\PGaL(V)$ are almost simple, see~\cite[Section~2.2]{XuGLP2011}.
\smallskip

We recall the following result of~\cite{XuGLP2011} in the form stated in~\cite[Proposition~2.8]{PSV2024}.

\thrml{080126a}
	Let $G \leq \GaL_a(q)$ act on $\F_q^a$ naturally and $a \geq 2$.
	\nmrt
		\tm{i} If $G \in \C_i$ for $i \in \{1, \dots, 7, \Sp, \mathrm{U}, \mathrm{O} \}$, then $G^{(k)} \cap \GaL_a(q) \in \C_i$
			for $k = 2$ if $i \in \{ 3, 6, \mathrm{Sp} \}$ and $k = 1$ otherwise.
		\tm{ii} If $G \in \C_9$, then $G^{(2)} \cap \GaL_a(q) \in \C_9$, unless $a = 4$, $q = 2$, and $G=\alt(7)$.
	\enmrt
\ethrm

Note that Aschbacher's theorem~\cite{A1984} applies not only to $\GaL_a(q)$ but to the automorphism groups of the classical groups in general.
Classes $\C_1, \dots, \C_9$ are defined similarly for the classical groups, and if a group $G$ belongs to some $\C_i$, $i = 1, \dots, 8$,
defined for a classical group, then $G$ lies in the same class but defined for $\GaL_a(q)$, when the classical form preserved by~$G$ is disregarded.

\subsection{Tensor decompositions}\label{ss:tensor-decompositions}

For several Aschbacher  classes $\C_i$, we need  more precise versions of Theorem~\ref{080126a}. We use the notation and arguments of~\cite[Section~3]{PSV2024}.

Let $V=U\otimes_{\mF}W$ be a nontrivial tensor decomposition over a field $\mF$. A semilinear transformation of $V$ that preserves both factors is induced by a pair $(x,y)\in\GaL(U)\times\GaL(W)$ with the same associated field automorphism. Its action on simple tensors is given by
\[
(u\otimes w)^{(x,y)}=u^x\otimes w^y.
\]
We write $\mu_U$ and $\mu_W$ for the homomorphisms from $\GaL(U)$ and $\GaL(W)$ to $\aut(\mF)$. The condition $\mu_U(x)=\mu_W(y)$ makes the displayed action well defined over $\mF$. Two such pairs induce the same transformation precisely when they differ by a pair of inverse scalars. Thus the projective actions on the two factors are well defined.

For a group $G$ of these transformations, let $G_U$ and $G_W$ denote its full projections in the sense of \cite[Section~3.1]{PSV2024}. They are the full preimages of its projective images under the maps $\GaL(U)\to\PGaL(U)$ and $\GaL(W)\to\PGaL(W)$. In particular, both projections contain the scalars of their respective spaces.

\lmml{060125r}
Let $V$ be a vector space over a finite field $\mF$, and let a group 
$$
G=V\rtimes G_0\leq\AGaL(V)
$$ 
be primitive affine with socle $V$. Suppose that $G_0$ contains $\mF^\times$ and preserves a nontrivial tensor decomposition $V=U\otimes_{\mF} W$, fixing each factor. Set
\[
K_0=(G_0)_U,\qquad M_0=(G_0)_W,\qquad
K=U\rtimes K_0,\qquad M=W\rtimes M_0.
\]
Then $K$ and $M$ are primitive affine. For $k\geq4$, write $\ov G_0$, $\ov K_0$ and $\ov M_0$ for the zero stabilizers in $G^{(k)}$, $K^{(k)}$ and $M^{(k)}$, respectively. Then 
$$
K^{(k)}=U\rtimes\ov K_0\leq\AGaL(U)\qaq M^{(k)}=W\rtimes\ov M_0\leq\AGaL(W).
$$ 
Moreover, $\ov G_0$ preserves both tensor factors and
$$
(\ov G_0)_U\leq\ov K_0,\qquad (\ov G_0)_W\leq\ov M_0.
$$
\elmm

\prf
Suppose that $K_0$ leaves invariant a nonzero proper $\mF_p$-subspace $U_1$ of $U$. Since $\mF^\times\leq K_0$, it is an $\mF$-subspace, and $U_1\otimes_{\mF}W$ is a nonzero proper $G_0$-invariant subspace of $V$. This contradicts the irreducibility of $G_0$ over $\mF_p$. Thus $K$ is primitive, and the same argument applies to $M$. The assertions about their $k$-closures follow from Lemmas~\ref{280425a} and~\ref{280425b}.

By the same lemmas, $\ov G_0\leq\GaL(V)$ and $\ov G_0$ is $(k-1)$-equivalent to $G_0$. In particular, $\ov G_0$ preserves the set of simple tensors, and hence the tensor decomposition by \cite[Lemma~4.4.5]{XuGLP2011}. When the factors have equal dimension, consider the pairs $(u\otimes w_1,u\otimes w_2)$ with $u\neq0$ and $w_1,w_2$ linearly independent. This relation is $G_0$-invariant and therefore $\ov G_0$-invariant. Interchanging the factors sends such pairs to pairs with distinct first projective factors. Thus $\ov G_0$ fixes both factors, as in \cite[Lemma~3.4]{PSV2024}.

Now \cite[Proposition~3.1]{PSV2024} gives $(k-1)$-equivalence of $(\ov G_0)_U$ and $K_0$, and also of $(\ov G_0)_W$ and $M_0$. Since these projections are semilinear,
\[
(\ov G_0)_U\leq K_0^{(k-1)}\cap\GaL(U)=\ov K_0,\qquad
(\ov G_0)_W\leq M_0^{(k-1)}\cap\GaL(W)=\ov M_0.
\]
The two equalities follow from Lemmas~\ref{280425a} and~\ref{280425b} applied to $K$ and $M$.
\eprf

Let $U$ be a vector space over a finite field $\F$, and let $V = U \otimes \dots \otimes U$ be the tensor product of $m\geq2$ copies of~$U$. The stabilizer of this tensor decomposition in $\GaL(V)$ is the group
\qtnl{310526a}
K:=(\GL(U)\wr_\otimes\sym(m))\rtimes\aut(\F),
\eqtn
where $\GL(U)\wr_\otimes\sym(m)=(\GL(U) \otimes \dots \otimes \GL(U)) \rtimes\sym(m)$ is the tensor wreath product, see~\cite[Formula~(4.4.3)]{XuGLP2011}. Denote by $\pi: K\to\sym(m)$ the homomorphism induced by the action of $K$ on the tensor factors. We have
$$
\ker(\pi)=(\GL(U) \otimes \dots \otimes \GL(U)) \rtimes \aut(\F).
$$

\lmml{080126b}
Let $V$ be a vector space over a finite field $\F$, and let $G$ be a primitive affine permutation 	group with socle~$V$. Set $G = V \rtimes G_0$, where $G_0 \leq \GaL(V)$, and assume that $\F^\times \leq G_0$. Suppose that $G_0$ preserves a tensor decomposition $V = U \otimes \dots \otimes U$ with $m\geq2$ factors, 	where $U$ is a vector space over $\F$, $\dim U \geq 2$, and $\pi(G_0)$ is a transitive subgroup of $\sym(m)$. If $k\geq4$, then
$$
\ov{G}=G^{(k)}=V\rtimes {\ov{G}_0}\qaq
\ov{G}_0\leq K,
$$
where $K$ is the group~\eqref{310526a}. 
\elmm

\prf The $k$-closure of $G$ is affine with the socle $V$ by Lemma~\ref{280425a}. The rest follows from \cite[Lemma~4.4.5~(2)]{XuGLP2011}, see the proof of \cite[Corollary~3.7]{PSV2024}.
\eprf

\section{Reduction to primitive basic affine groups}\label{s:redtoaffine}

\subsection{Reduction to primitive basic groups}\label{ss:basic-primitive}
Let $G\le\sym(\Omega)$ and $\star\in\{\times,\wr,~\uparrow~\}$. By a \emph{$\star$-embedding of $G$}, we mean  a pair of groups $K\le\sym(\Delta)$ and $M\le\sym(\Gamma)$, together with an embedding $f:G\to K\star M$, where  $K\star M$ is the permutation group induced by the action of the direct product (respectively, wreath product) of~$K$ and~$M$ on  $\Delta\cup\Gamma$ (respectively, $\Delta\times\Gamma$, $\Delta^{|\Gamma|}$) if $\star=\times$ (respectively, $\wr$, $\uparrow$). In this case,
\qtnl{020325b}
n=\css
n_K+n_M &\text{if $\star=\times$,}\\
n_K\cdot n_M &\text{if $\star=\wr$,}\\
{n_K}^{n_M} &\text{if $\star=\uparrow$,}\\
\ecss
\eqtn
where $n_K=|\Delta|$ and $n_M=|\Gamma|$. Recall (see \cite[Section~4.3]{CB}) that a permutation group is said to be \emph{non-basic} if it can be embedded into a wreath product in product action; it is \emph{basic} otherwise.

\lmml{020325a}
Given a permutation group $G$ of degree $n$, one can test in time $\poly(n)$ whether $G$ is primitive basic. If it is not, then a $\star$-embedding of $G$ can be found within the same time.
\elmm
\prf
See~\cite[Theorem~2.3]{PonomarenkoV2024}.
\eprf

\subsection{Reduction to primitive basic affine groups}\label{ss:basic-primitive-affine}
Recall that $\fK_{n,d}$ is the class of all $\alt(d)$-free permutation groups of degree at most~$n$. The following lemma reduces the problem to primitive basic affine groups.

\lmml{290624d}
For $k\geq4$, the $k$-closure of any primitive basic non-affine group in~$\fK_{n,d}$ can be found in time $\poly(n^{k+d})$.
\elmm

\prf
Let $G\in\fK_{n,d}$ be a primitive basic group. Assume that it is not affine. By \cite[Theorem~4.6]{CB}, the group $G$ is either of diagonal type or almost simple. If $n\leq24$, we can test the elements of $\sym(n)$ for membership in $G^{(k)}$ using the orbits of $G$ on $k$-tuples in time $\poly(n^k)$. Thus assume $n>24$.

 By~\cite[Theorem~2]{PS1992}, if $G$ and $G^{(k)}$ have different socles, then $G$ is $k$-transitive or~$\ov G:=G^{(k)}$ preserves a nontrivial product decomposition. The latter is impossible because $G$ is basic. In the former case, $G$ is $4$-transitive and $n>24$, so $\alt(n)\leq G$ by the classification of $4$-transitive groups (see, e.g., \cite[Table~7.4]{CB}). Then $G$ and $\ov G$ both have socle $\alt(n)$, a contradiction. Hence
\qtnl{180126a}
\soc(G)=\soc(\ov G):=S.
\eqtn

By Remark~\ref{110425b}, we may assume that $d\geq25$. Write $S=T_1\times\cdots\times T_m$, where the~$T_i$ are isomorphic nonabelian simple groups. If $G$ is almost simple, then $m=1$ and $|S|\leq |G|=\poly(n^d)$ by~\eqref{080125a}. If $G$ is of diagonal type, then $m\geq2$ and $n=|T_1|^{m-1}$, so $|S|=|T_1|^m\leq n^2$. In either case we can list the elements of~$S$ in time $\poly(n^d)$. The normal closure in $S$ of an element is the product of the factors on which its projection is nontrivial. Thus computing the distinct nontrivial normal closures of least order gives the factors $T_i$ and their number $m$ within the same time.

Suppose that $m\geq d$ and let $P\leq\sym(m)$ be the group induced by $G$ on the simple factors of $S$. Since $P$ is a quotient of $G$, the inclusion $\alt(m)\leq P$ would imply that $\alt(d)$ is a section of $G$. Thus $P$ does not contain $\alt(m)$. By~\cite[Theorem~1.1]{Faw}, the group $G$ has a base of size two. Lemma~\ref{090126b} gives $\ov G=G$, and we are done.

Now let $m<d$. By~\eqref{180126a}, we have $\ov G\leq N_{\sym(\Omega)}(S)$. Every nonabelian finite simple group is generated by two elements~\cite[Theorem~B]{AG1984}. By inspecting the pairs of elements of each $T_i$, we obtain a generating set $s_1,\ldots,s_t$ of $S$ with $t\leq2m$ in time $\poly(n^d)$.

For each tuple $(u_1,\ldots,u_t)\in S^t$, we test whether $s_i\mapsto u_i$ extends to an automorphism of $S$. For each resulting automorphism, we find an inducing permutation whenever one exists. Both steps take polynomial time by~\cite[Lemma~3.5 and the following remark]{LuksM2011}. The permutations inducing a given automorphism, when they exist, form a coset of $C=C_{\sym(\Omega)}(S)$. We compute $C$ by~\cite[Lemma~3.3]{LuksM2011}, and $|C|\leq n$ since $S$ is transitive. Thus we can list the normalizer in time $n|S|^t\poly(n)$. If $m=1$, then $|S|^t\leq |G|^2=\poly(n^d)$. If $m\geq2$, then $|S|^t\leq n^{4m}<n^{4d}$. Hence the normalizer can be listed in time $\poly(n^d)$.

Among the elements of $N_{\sym(\Omega)}(S)$ we retain those that preserve each $k$-orbit of~$G$. These are precisely the elements of $\ov G$, and a generating set of $\ov G$ can be found in time $\poly(n^{k+d})$.
\eprf

\section{Primitive basic affine groups: reductions}\label{260126a}

Let $G=V\rtimes G_0$ be a nonsolvable primitive basic affine group in $\fK_{n,d}$, where $n=|V|=p^f$. We first regard $V$ as a vector space over $\mF_p$. The group $G_0$ is irreducible and linearly primitive over $\mF_p$. Indeed, a nontrivial direct sum decomposition permuted by $G_0$ would give a product decomposition preserved by $G$, contrary to the assumption that $G$ is basic. In this section we construct either a tensor decomposition to which Lemma~\ref{060125r} applies after adjoining scalars, or the groups to which we apply Theorem~\ref{150126b}.

\subsection{The field of scalars}\label{ss:affine-scalars}

We first state the construction for a normal subgroup that will also be used below. We then apply it to the last term of the derived series of $G_0$ to choose the field of scalars. Finally, we record the properties needed after adjoining these scalars.

\lmml{normal-subgroup-construction}
Let $\mK$ be a finite field, let $V=\mK^b$, and let $P\leq\GL_b(\mK)$ be linearly primitive on $V$. Let $N\trianglelefteq P$, and put
\[
A_N=\operatorname{End}_{\mK N}(V),\qquad \mE=Z(A_N).
\]
Then $\mE$ is a field normalized by $P$, and $A_N\simeq M_m(\mE)$ for some $m\geq1$. If $m=1$, then $N$ is irreducible over $\mK$ and absolutely irreducible over $\mE$. If $m>1$, there is an $\mE$-linear identification
$$
V=U\otimes_{\mE} W,\qquad \dim_{\mE} W=m,
$$
under which $N$ acts on $U$ and trivially on $W$, and $P$ preserves both tensor factors. If $N$ contains a nonscalar element over $\mE$, then $\dim_{\mE} U>1$.

Furthermore, given $P$ and $N$, one can find in time $\poly(|V|)$ the field $\mE$, a basis of $V$ over $\mE$, and, when $m>1$, the tensor isomorphism and the induced actions on its factors of the given generators of $P$.
\elmm

\prf
By Clifford's theorem the restriction of $V$ to $N$ is completely reducible, and the group~$P$ permutes its homogeneous components. Linear primitivity implies that there is only one homogeneous component. Hence $V$ is a direct sum of $m$ copies of a simple $\mK N$-module $U$. The endomorphism ring of the simple $N$-module $U$ is a finite field by Schur's lemma and Wedderburn's theorem. Consequently 
$$
A_N\simeq M_m(\mE), 
$$
and $\mE$ acts on each copy of $U$ as its field of commuting endomorphisms. Both $A_N$ and $\mE$ are normalized by~$P$.

If $m=1$, then $V$ is simple over $\mK N$, $A_N=\mE$, and $N$ is absolutely irreducible on $V$ over $\mE$. Suppose that $m>1$. Let $W=\operatorname{Hom}_{\mK N}(U,V)$. Then the mapping 
$$
U\otimes_{\mE} W\longrightarrow V,\qquad u\otimes h\longmapsto h(u).
$$
is an $\mE$-linear isomorphism. Under this identification, the algebra $A_N$ acts as $I_U\otimes\operatorname{End}_{\mE}(W)$, and $N$ acts on $U$ and trivially on $W$. If $N$ contains a nonscalar element over $\mE$, then $\dim_{\mE} U>1$. Also $\dim_{\mE} W=m>1$.

It remains to prove that $P$ preserves both tensor factors. Since $N\trianglelefteq P$, every $g\in P$ normalizes $A_N$ and its center $\mE$. Let $\sigma$ be the automorphism of $\mE$
induced by~$g$, and let $\widehat\sigma$ act entrywise in chosen tensor bases of $U$ and $W$. Then $\widehat\sigma$ normalizes $A_N=I_U\otimes\operatorname{End}_{\mE}(W)$, so
$$
t=g\widehat\sigma^{-1}\in N_{\GL_{\mE}(V)}(A_N).
$$
By the Skolem--Noether theorem~\cite[Section~12.6]{Pierce1982}, conjugation by $t=g\widehat\sigma^{-1}$ on $A_N$
is induced by $I_U\otimes y$ for some $y\in\GL_{\mE}(W)$.
Hence $(I_U\otimes y)^{-1}t$ centralizes $A_N$ and therefore
equals $x\otimes I_W$ for some $x\in\GL_{\mE}(U)$.
Thus $g=(x\otimes y)\widehat\sigma$, which proves the assertion.

Put $n=|V|$.  We now describe the construction and verify that it takes time $\poly(n)$. The algebra $A_N$ and its center are found by solving linear equations over~$\mK$. The field $\mE$ has at most $n$ elements, so one can find a generator of $\mE$ by inspecting its elements and then find a basis of $V$ over $\mE$. A simple submodule~$U$ can be found as a cyclic submodule of least dimension among those generated by the nonzero vectors of $V$. For each vector, its cyclic submodule is computed by closing its linear span under the generators of $N$. The space $W$ and the evaluation isomorphism are obtained by linear algebra. The actions of generators on the factors can be found in the resulting tensor basis. After the inverse field automorphism is applied, a nonzero block of a matrix written as a Kronecker product gives one factor up to scalars, and the other factor is recovered from the scalar multiples of that block.
\eprf

\rmrkl{normal-subgroup-homogeneous}
The conclusions of Lemma~\ref{normal-subgroup-construction} remain valid if linear primitivity of~$P$ is replaced by the assumption that $V$ is a direct sum of isomorphic simple $\mK N$-modules. Indeed, the proof uses linear primitivity only to establish this property.
\ermrk

We now choose the field by applying Lemma~\ref{normal-subgroup-construction} to the group $N$ being the last term of the derived series.

\lmml{050325e}
Let $D$ be the last term of the derived series of $G_0$, and put
$$
\mF=Z(A_D),\qquad q=|\mF|,\qquad a=\dim_{\mF}V.
$$
In time $\poly(n)$ one can find $D$, the field $\mF$,
and an identification $V=V(a,q)$, where $n=q^a$.
The field $\mF$ is normalized by $G_0$,
and one of the following holds.

\nmrt
\tm{i} The group $G_0$ preserves both factors of a tensor decomposition $V=U\otimes_{\mF}W$ that can be found within the same time, with $\dim_{\mF}U,\dim_{\mF}W>1$.
\tm{ii} The group $D$ is irreducible over $\mF_p$, and $\mF=\operatorname{End}_{\mF_p D}(V)$ contains every field in $\operatorname{End}_{\mF_p}(V)$ normalized by $G_0$. In particular, $a$ is least possible among the dimensions of $V$ over fields normalized by $G_0$.
\enmrt
\elmm

\prf
Find $D$ by taking successive derived subgroups and apply Lemma~\ref{normal-subgroup-construction} to the groups $N=D$ and $P=G_0$. The group $D$ is nontrivial and perfect because $G_0$ is nonsolvable. Thus $D$ cannot consist of scalars over $Z(A_D)$. If $m>1$, we obtain~(i). If $m=1$, then $D$ is irreducible over $\mF_p$ and $A_D=\mF$. For any field normalized by~$G_0$, the induced group of field automorphisms is cyclic. Therefore $D$ centralizes that field, which is consequently contained in $A_D=\mF$. This proves (ii).
\eprf

For the remainder of Section~\ref{260126a}, retain the notation $D$, $\mF$, $a$, and $q$ from Lemma~\ref{050325e}. In both cases of that lemma, put
$$
Z=\mF^\times,\qquad H_0=G_0Z,\qquad H=V\rtimes H_0.
$$
Thus $H_0\leq\GaL(V)$ over $\mF$. The group $H$ is primitive basic since it contains $G$, and also $H\in\fK_{n,d}$ since $H_0/\mF^\times$ is an image of $G_0$ and the scalar and translation groups are solvable. In case~(i), the scalar group also preserves both tensor factors. The group~$D$ is the last term of the derived series of $H_0$ as well, since $D$ is perfect and the quotient group $H_0/D$ is solvable.

For the rest of this subsection, assume that case~{\rm(ii)} of Lemma~\ref{050325e} holds, and put 
$$
H_1=H_0\cap\GL(V),
$$ 
where $\GL(V)$ is taken over $\mF$. The next two results describe the linear part and the field structures of $H_0$.

\crllrl{080526d}
The group $H_1$ is absolutely irreducible over $\mF$, and every field in $\operatorname{End}_{\mF_p}(V)$ normalized by $H_0$ is contained in $\mF$. In particular, $a$ is least possible among the dimensions of $V$ over fields normalized by $H_0$. For the induced action on $\mF$ we have
$$
\mu(H_0)=\mu(G_0),\qquad
\mF^{\mu(H_0)}=\operatorname{End}_{\mF_pG_0}(V).
$$
In time $\poly(n^d)$, one can list all elements of $H_1$ and find an element $C\in H_0$ such that $\mu(H_0)=\langle\mu(C)\rangle$.
\ecrllr

\prf
The group $H_1$ contains $D$, which is absolutely irreducible over $\mF$. Any field normalized by $H_0$ is normalized by $G_0$ and hence is contained in $\mF$ by Lemma~\ref{050325e}(ii). Adjoining scalars does not change the field image. The endomorphisms commuting with $G_0$ lie in $\operatorname{End}_{\mF_pD}(V)=\mF$ and are precisely the scalars fixed by the field image of $G_0$.  By the order bound~\eqref{080125a}, one can list all elements of $H_0$ and compute their images under $\mu$ in time $\poly(n^d)$. This gives all elements of $H_1=\ker(\mu|_{H_0})$
and an element $C$ with the required property.
\eprf

\crllrl{230525a}
The group $H_0$ preserves no proper subfield structure of $\mF$. In fact, $H_1$ is not conjugate in $\GL_a(q)$ to a subgroup of $\GL_a(q_0)\mF^\times$ for any proper subfield~$\mF_{q_0}$ of $\mF$.
\ecrllr

\prf
By~\cite[Formula~(4.5.2)]{XuGLP2011}, if $H_0$ preserves a proper subfield structure, then $H_1$ is conjugate in $\GL_a(q)$ to a subgroup of $\GL_a(q_0)\mF^\times$ for some proper subfield $\mF_{q_0}$ of~$\mF$. Thus it suffices to prove the second assertion. Suppose, after conjugation, that
$H_1\leq\GL_a(q_0)\mF^\times$.
Since the quotient
$\GL_a(q_0)\mF^\times/\GL_a(q_0)$ is abelian
and $D\leq H_1$ is perfect, we have
$D\leq\GL_a(q_0)$.
Consequently, $D$ leaves invariant the nonzero proper
$\mF_p$-subspace $\mF_{q_0}^{\,a}$ of $V$,
contrary to Lemma~\ref{050325e}(ii).
\eprf

\subsection{Normal subgroups and tensor decompositions}\label{ss:affine-normal-subgroups}
Throughout this subsection, we assume that the group $D$ is irreducible over $\mF_p$. In the next two lemmas, we consider groups $P$ and $L$ such that
$$
H_0\leq P\leq\GaL(V),\qquad L\trianglelefteq P,\qquad
Z<L\leq P\cap\GL(V).
$$

\lmml{050325a}
If $L$ is not absolutely irreducible over $\mF$, then $P$ preserves both factors of a nontrivial tensor decomposition $V=U\otimes_{\mF}W$. For $P=H_0$, one can test absolute irreducibility of $L$ and, if necessary, find such a decomposition in time $\poly(n^d)$.
\elmm
\prf
Since $G_0\leq P$, the group $P$ is linearly primitive over $\mF_p$. Apply Lemma~\ref{normal-subgroup-construction} with $\mK=\mF_p$ and $N=L$. Since the group $L$ is $\mF$-linear and contains $Z$, we have $\mF\subseteq Z(A_L)$. Conversely, $Z(A_L)$ is a field normalized by $P$ and hence by $G_0$. Therefore $Z(A_L)\subseteq\mF$ by Lemma~\ref{050325e}(ii). Thus $Z(A_L)=\mF$.

It follows that $L$ is absolutely irreducible over $\mF$ if and only if $A_L=\mF$. Otherwise, Lemma~\ref{normal-subgroup-construction} yields the required tensor decomposition, which is nontrivial since $L$ contains a nonscalar element. For $P=H_0$, the algebra $A_L$ can be computed by solving linear equations over $\mF_p$, and the required time bound follows from Lemma~\ref{normal-subgroup-construction}.
\eprf

\lmml{simple-projective-quotient}
If $L$ is absolutely irreducible over $\mF$ and $L/Z$ is nonabelian simple, then $P/Z$ is almost simple with socle $L/Z$.
\elmm
\prf
Put $S=[L,L]$. Since $L/Z$ is perfect, we have $L=ZS$ and hence $S=[S,S]$. Moreover, $S$ is absolutely irreducible over $\mF$. Put $E=C_{P/Z}(L/Z)$. For every $gZ\in E$, the map $s\mapsto[s,g]$ is a homomorphism from $S$ to $Z$, and hence is trivial by the perfection of $S$. By Schur's lemma,
$$
E\cap((P\cap\GL(V))/Z)=1.
$$
Since $E$ and $(P\cap\GL(V))/Z$ are normal subgroups of $P/Z$, they centralize each other. In particular, $E$ centralizes $DZ/Z$.

Thus, for every $gZ\in E$, the map $d\mapsto[d,g]$ is a homomorphism from $D$ to $Z$ and is trivial by the perfection of $D$. Consequently,
$$
g\in\operatorname{End}_{\mF_p D}(V)^\times
=\mF^\times=Z,
$$
where the first equality follows from Lemma~\ref{050325e}(ii). Hence $E=1$. It follows that $P/Z$ embeds in $\aut(L/Z)$ by conjugation, and its image contains the inner automorphisms of $L/Z$. This proves the assertion.
\eprf

In the case $P=H_0$, the conclusion of Lemma~\ref{simple-projective-quotient} implies that $H_0$ can be generated by at most four elements, by \cite{DallaVoltaLucchini1995} and the cyclicity of $Z$. This enables us to apply the following lemma to test whether $H_0$ preserves a nontrivial tensor decomposition of $V$ with both factors fixed.

\lmml{recognize-fixed-tensor}
Let $P\leq\GaL(V)$ be irreducible over $\mF_p$ and given by a bounded number of generators. In time $\poly(|V|)$ one can test whether $P$ preserves a nontrivial tensor decomposition $V=U\otimes_{\mF}W$, fixing both factors, and, if so, find such a decomposition.
\elmm

\prf
Write $g_1,\dots,g_\ell$ for the given generators and put $\sigma_i=\mu(g_i)$, $i=1,\ldots,\ell$. For each factorization $a=bc$ with $2\leq b\leq c$, let $U=\mF^b$. Inspect all tuples $(x_1,\dots,x_\ell)$ in $\GaL(U)$ with $\mu_U(x_i)=\sigma_i$. There are at most $q^{\ell b^2}\leq |V|^\ell$ such tuples. For each tuple, consider the operators
$$
x_i^\vee\otimes g_i\quad (1\leq i\leq\ell)
\quad\text{on }U^*\otimes_{\mF}V,
$$
where $x_i^\vee$ is the semilinear dual of $x_i$ defined by $(x_i^\vee f)(u)=\sigma_i(f(x_i^{-1}u))$. Include also the scalar transformation defined by a generator of $\mF^\times$ and compute the composition factors for these operators over $\mF_p$. The scalar generator ensures that all invariant subspaces and all module isomorphisms are $\mF$-linear. Thus the operators induce semilinear transformations $y_i$ on each composition factor.

For each such factor $W$ of $\mF$-dimension $c$, solve the linear equations over $\mF_p$ for an $\mF$-linear map $A:V\to U\otimes_{\mF}W$ satisfying
$$
Ag_i=(x_i\otimes y_i)A,\qquad 1\leq i\leq\ell.
$$
A nonzero solution is injective by the irreducibility of $P$ and hence is an isomorphism yielding the required decomposition.

Conversely, let $P$ preserve  both factors of a decomposition $V=U\otimes_{\mF}W$. Choose lifts $x_i$ and $y_i$ of the induced transformations on the factors such that $g_i=x_i\otimes y_i$. Under the natural identification
$$
U^*\otimes_{\mF}V\simeq
\operatorname{End}_{\mF}(U)\otimes_{\mF}W,
$$
the operator $x_i^\vee\otimes g_i$ acts by
$$
B\otimes w\mapsto x_i B x_i^{-1}\otimes y_i(w).
$$
Hence $\mF I_U\otimes W$ is invariant and affords the action on $W$. It is simple for the indicated operators and scalars, since a proper nonzero invariant $\mF$-subspace of $W$ would give one of $V$ after tensoring with $U$. Thus $W$ occurs among the composition factors tested by the algorithm.

The $\mF_p$-dimension of $U^*\otimes_{\mF}V$ is polynomial in $\log|V|$.
We compute a composition series by recursively finding common invariant
subspaces in the current modules and their quotients, using the algorithm
in~\cite[Exercises~6.14--6.17]{IvanyosRonyai1999}.
The polynomial factoring oracle can be implemented deterministically
in time polynomial in $p$ and the input length~\cite[p.~96]{IvanyosRonyai1999}.
Since $p\leq |V|$ and $\ell$ is bounded, the entire computation takes time $\poly(|V|)$.
\eprf

\subsection{The reduction theorem}\label{ss:affine-reduction-theorem}

We are now ready to prove the main result of this section. It reduces the problem of finding the zero stabilizer in the $k$-closure of $G$ to two cases. In the first case, a tensor decomposition enables us to apply Lemma~\ref{060125r}. In the second case, we obtain an absolutely irreducible normal subgroup of $H_0$ that will be used in Section~\ref{s:affine-overgroup} to construct a small overgroup of this stabilizer.

\thrml{140226b}
Let $G=V\rtimes G_0$ be a nonsolvable primitive basic affine group  in~$\fK_{n,d}$, where $n=p^f$, and let $D$ be the last term of the derived series of $G_0$. Put
$$
\mF=Z(\operatorname{End}_{\mF_pD}(V)),\qquad
q=|\mF|,\qquad a=\dim_{\mF}V,
$$
and
$$
Z=\mF^\times,\qquad H_0=G_0Z,\qquad H=V\rtimes H_0.
$$
In time $\poly(n^d)$ one can construct $\mF$, an identification $V=V(a,q)$, and the group~$H$, and find one of the following.

\nmrt
\tm{a} A nontrivial tensor decomposition $V=U\otimes_{\mF}W$ whose factors are preserved
individually by $H_0$.

\tm{b} An absolutely irreducible subgroup $L\leq DZ$ such that $L/Z$ is a minimal normal subgroup of $H_0/Z$.
\enmrt

Moreover, if the quotient group $L/Z$ in {\rm(b)} is nonabelian simple, then no decomposition as in {\rm(a)} exists.
\ethrm

\prf
Apply Lemma~\ref{050325e} and adjoin the scalars to construct $H$. In case~{\rm(i)} of that lemma, the scalars preserve both tensor factors, so we obtain~{\rm(a)}. We may therefore assume that $D$ is irreducible over $\mF_p$.

Since $D$ is normal in $G_0$ and centralizes $Z$, the group $DZ/Z$ is normal in $H_0/Z$. It is nontrivial since $D$ is nontrivial and perfect. For each $x\in DZ\setminus Z$, form $\langle Z,x^{H_0}\rangle$ and choose a group $L$ of least order among the groups so obtained. Then $L/Z$ is minimal normal in $H_0/Z$. Indeed, the full preimage of any nontrivial normal subgroup of $H_0/Z$ contained in $L/Z$ contains $\langle Z,x^{H_0}\rangle$ for some $x\in L\setminus Z$. The computation takes time polynomial in $n$ and $|H_0|$, hence time $\poly(n^d)$ by~\eqref{080125a}.

Since $Z<L\leq DZ\leq H_0\cap\GL(V)$, we can apply Lemma~\ref{050325a} with $P=H_0$. If $L$ is not absolutely irreducible over $\mF$, we obtain~{\rm(a)}. We may thus assume that $L$ is absolutely irreducible. If $L/Z$ is abelian or is not simple, we return $L$ as in~{\rm(b)}.

Finally, suppose that $L/Z$ is nonabelian simple. By Lemma~\ref{simple-projective-quotient}, $H_0/Z$ is almost simple. Thus $H_0$ has at most four generators by~\cite{DallaVoltaLucchini1995} and the cyclicity of $Z$. Using~\eqref{080125a}, we can find such a generating tuple by enumeration in time $\poly(n^d)$. Apply Lemma~\ref{recognize-fixed-tensor} to $H_0$ with this tuple. If a decomposition as in~{\rm(a)} exists, we return it. Otherwise we return $L$ as in~{\rm(b)}, which also proves the last assertion.
\eprf

\section{Primitive basic affine groups: finding a group containing the zero stabilizer}\label{s:affine-overgroup}

Suppose that the algorithm of Theorem~\ref{140226b} returns $L$ as in~{\rm(b)}. As observed after Lemma~\ref{050325e}, $H$ is a nonsolvable primitive basic affine group in $\fK_{n,d}$, and $D$ is the last term of the derived series of $H_0$.

Put $A_N=\operatorname{End}_{\mF_pN}(V)$ for $N=D,L$. Since $L\leq DZ$ and $Z\subseteq Z(A_D)$, every element of $A_D$ commutes with $L$. Moreover, every element of $A_L$ is $\mF$-linear since $Z\leq L$. Thus, by the absolute irreducibility of $L$ and Schur's lemma,
$$
\mF\subseteq A_D\subseteq A_L=\operatorname{End}_{\mF L}(V)=\mF.
$$
If $L/Z$ is nonabelian simple, the last assertion of Theorem~\ref{140226b} excludes a decomposition as in~{\rm(a)}. Hence $H$ satisfies all the hypotheses of the following theorem. In the following theorem and its proof, we write $G$ and $G_0$ for $H$ and $H_0$, respectively.

\thrml{150126b}
Let $G=V\rtimes G_0$ be a nonsolvable primitive basic affine group in~$\fK_{n,d}$,  let $D$ be the last term of the derived series of $G_0$, and let $L\trianglelefteq G_0$. Suppose that the following conditions hold.

\nmrt
\tm{i} $\mF=\operatorname{End}_{\mF_pD}(V)$ is a field
and $Z=\mF^\times\leq G_0$.

\tm{ii} $L\leq DZ$ is absolutely irreducible over $\mF$
and $L/Z$ is a minimal normal subgroup of $G_0/Z$.

\tm{iii} If $L/Z$ is nonabelian simple, then $G_0$
preserves no nontrivial tensor decomposition over $\mF$
with both factors fixed.
\enmrt

Then in time $\poly(n^d)$ one can construct a group
$N^*\leq\GaL(V)$ containing $(G^{(4)})_0$
and list all elements of $N^*$.
\ethrm

\begin{proof}[Proof of Theorem~\ref{150126b}]
Put $q=|\mF|$, $a=\dim_{\mF}V$, and $\ov G=G^{(4)}$. Since $D$ is normal in $G_0$, the group $G_0$ normalizes $\mF$ and hence lies in $\GaL(V)$. By Lemma~\ref{normal-subgroup-construction} with $\mK=\mF_p$ and $N=D$, the group $D$ is irreducible over $\mF_p$ since its commuting algebra is a field. By Lemmas~\ref{280425a} and~\ref{280425b}, our goal is to find $N^*$ such that
\qtnl{260126b}
\ov G_0=G_0^{(3)}\cap\GaL(V)\leq N^*.
\eqtn
Write $\mu$ for the homomorphism induced by the action on the field and fix $C\in G_0$ such that $\mu(C)$ generates $\mu(G_0)$, taking $C=1$ if $\mu(G_0)=1$. Such an element can be found by inspecting the elements of $G_0$ in time $\poly(n^d)$ by~\eqref{080125a}. By Lemmas~\ref{280425a} and~\ref{280425b}, $\ov G_0$ is $3$-equivalent to $G_0$ on $V$ and $\mu(\ov G_0)=\mu(G_0)$.

We construct $N^*$ by considering five cases in succession. In each case we assume that none of the preceding cases occurs.

\medskip
\noindent\textbf{Case 1. Small dimension.}
Let $a_0$ be the constant from Lemma~\ref{080126c} in Appendix~\ref{app:PSV2024}. If $a\leq a_0$, list $\GaL(V)$ and take $N^*=\GaL(V)$. This takes time $\poly(n)$ since $|\GaL(V)|\le q^{a^2}[\mF:\mF_p]$.

\medskip
\noindent\textbf{Case 2. $G_0$ has a regular orbit on $V$.}
Then $G_0$ is $2$-closed by Lemma~\ref{090126b}, and we may take $N^*=G_0$. This condition can be checked by inspecting the elements of $G_0$ and finding the stabilizers of vectors. For $a>a_0$, this applies when $L/Z$ is abelian by Lemma~\ref{080126c} with $F=L$. It also applies when $G_0$ lies in $\C_6$. In that case $G_0$ normalizes an absolutely irreducible subgroup $R$ of symplectic type, with $Z(R)\leq Z$ and $R/Z(R)$ elementary abelian~\cite[Section~4.6]{KL1990}. The subgroup $F=ZR$ satisfies the hypotheses of Lemma~\ref{080126c}.

\medskip
Henceforth we assume that $a>a_0$ and that $G_0$ has no regular orbit on $V$. In particular, $L/Z$ is nonabelian by Lemma~\ref{080126c}.

\medskip
\noindent\textbf{Case 3. $L/Z$ is not simple.}
Since $L/Z$ is a nonabelian minimal normal subgroup of $G_0/Z$, we can write 
$$
L/Z=T_1\times\cdots\times T_m, 
$$ 
where $m\geq2$ and the $T_i$ are isomorphic nonabelian simple groups. Let $L_i$ be the full preimage of $T_i$ in $L$. Then $L=L_1\cdots L_m$, and the $L_i$ commute pairwise. Indeed, for $i\neq j$ and $y\in L_j$, the map $xZ\mapsto[x,y]$ is a homomorphism from the perfect group $L_i/Z$ to $Z$ and hence is trivial.

\smallskip
\noindent\textit{Construction of the tensor decomposition.}
For each $i$, the space $V$ is a direct sum of isomorphic simple $\mF L_i$-modules. Indeed, the translates of a simple $\mF L_i$-submodule by the other $L_j$ are isomorphic to it and together span $V$ by irreducibility of $L$. Moreover, the center of $\operatorname{End}_{\mF L_i}(V)$ centralizes all the $L_j$ and hence equals $\mF$ by absolute irreducibility of $L$.

By Lemma~\ref{normal-subgroup-construction} and Remark~\ref{normal-subgroup-homogeneous}, for a simple $\mF L_1$-submodule $U_1$ we have
\[
 V\simeq U_1\otimes_{\mF}W,\qquad W=\operatorname{Hom}_{\mF L_1}(U_1,V).
\]
The remaining $L_j$ act on $W$ by left composition. Their product acts absolutely irreducibly, since even after extending scalars a proper nonzero invariant subspace of $W$ would yield one of $V$ by tensoring with $U_1$. Repeating this construction on the successive multiplicity spaces gives
\[
 V\simeq U_1\otimes_{\mF}\cdots\otimes_{\mF}U_m,
\]
where each $L_i$ acts absolutely irreducibly on $U_i$ and its action on $V$ is obtained by tensoring this action with the identities on the other factors.

\smallskip
\noindent\textit{Preservation of the tensor decomposition.}
By absolute irreducibility, the $\mF$-algebra generated by $L_i$ is the full matrix algebra on the $i$-th factor tensored with the identities on the others. By minimal normality of $L/Z$, the group $G_0$ permutes the~$T_i$ transitively and hence permutes these algebras transitively. Thus the $U_i$ have a common dimension $r\geq2$, since each $L_i$ contains a nonscalar element. Identify them with $U=V(r,q)$, so that
\qtnl{170526a}
a=r^m\qaq n=q^{r^m}.
\eqtn
After removing the induced factor permutation and field automorphism from any $g\in G_0$, we obtain a linear transformation normalizing each factor algebra. By the Skolem--Noether theorem, a tensor product of linear transformations induces the same conjugation on each factor algebra. The two transformations differ by a scalar since these algebras generate $\operatorname{End}_{\mF}(V)$. Thus $G_0$ preserves the tensor power and acts transitively on its factors. We shall use this argument in Case~5 for another semilinear group and its absolutely irreducible normal subgroup.

\smallskip
\noindent\textit{Computation of $N^*$.}
By Lemma~\ref{080126b}, we may take the full stabilizer of this tensor power, since
\qtnl{210526a}
\ov G_0\leq N^*=K=(\GL(U)\wr_\otimes\sym(m))\rtimes\aut(\mF).
\eqtn
To find $L_1$, choose a group of least order among $\langle Z,x^L\rangle$ for $x\in L\setminus Z$. Its image in $L/Z$ is a minimal normal subgroup and hence one of the $T_i$. The distinct $G_0$-conjugates of $L_1$ give all the $L_i$. By~\eqref{080125a} and the algorithm in Lemma~\ref{normal-subgroup-construction}, these groups and the tensor decomposition can be found in time $\poly(n^d)$.

To list $N^*$, combine tensor products of $m$ elements of $\GL(U)$ with factor permutations and field automorphisms. By~\eqref{170526a}, the number of candidates is at most
\[
 q^{mr^2}m![\mF:\mF_p]\leq n^3[\mF:\mF_p],
\]
since $mr^2\leq 2r^m$ and $m!\leq 2^{\binom m2}\leq q^{r^m}$ for $m,r\geq2$.

\medskip

It remains to consider the case where $T=L/Z$ is nonabelian simple. By Lemma~\ref{simple-projective-quotient}, $G_0/Z$ is almost simple with socle $T$.

\medskip
\noindent\textbf{Case 4. $G_0$ preserves a nontrivial tensor power.}
By hypothesis~{\rm(iii)}, $G_0$ acts transitively on the factors of any such tensor power. Indeed, otherwise grouping the factors in one orbit and those in its complement would give a nontrivial tensor decomposition with both factors fixed.

Find a generating tuple $g_1,\ldots,g_\ell$ of $G_0$ with $\ell\leq4$ as in the proof of Theorem~\ref{140226b}. For each $a=r^t$ with $r,t\geq2$, list the elements of the group $K$ in~\eqref{310526a} on the standard tensor power $(\mF^r)^{\otimes t}$ as in Case~3.

For each tuple $(h_1,\ldots,h_\ell)\in K^\ell$, solve the linear equations over $\mF_p$ for an $\mF$-linear map $A:V\to(\mF^r)^{\otimes t}$ satisfying
\[
Ag_i=h_iA,\qquad i=1,\ldots,\ell.
\]
Every nonzero solution is invertible by irreducibility of $G_0$ and yields $AG_0A^{-1}\leq K$. Conversely, any tensor power preserved by $G_0$ gives such a solution upon choosing bases in its factors.

Thus, by Lemma~\ref{080126b}, we may take $N^*=A^{-1}KA$. The computation takes time $\poly(n^d)$, because  $\ell\leq4$ and $|K|\leq n^3[\mF:\mF_p]$. 

\medskip
\noindent\textbf{Case 5. $G_0$ preserves no nontrivial tensor power.}
Suppose that the search in Case~4 has found no such decomposition. Since $L$ is irreducible, the lines in any $T$-orbit on $\mathbb P(V)$ span $V$. Thus $a\leq |T|$. If $|T|\leq24!$, we take $N^*=\GaL(V)$ and list its elements in time $\poly(n)$ as in Case~1. Henceforth assume that $|T|>24!$ and put $Q=\ov G_0$.

\smallskip
\noindent\textit{Almost simplicity of $Q/Z$.}
Choose a minimal normal subgroup $J/Z$ of $Q/Z$ contained in $(Q\cap\GL(V))/Z$. Such a subgroup exists since the latter is normal and contains $T$. By Lemma~\ref{050325a} with $P=Q$, the group $J$ is absolutely irreducible, since otherwise $Q$ and hence $G_0$ would fix both factors of a nontrivial tensor decomposition, contrary to~{\rm(iii)}.

If $J/Z$ were abelian, it would be elementary abelian by minimal normality. Since $a>a_0$ and $G_0\leq N_{\GaL(V)}(J)$, Lemma~\ref{080126c} would then give a regular orbit for $G_0$, as in Case~2. If $J/Z$ were a product of several nonabelian simple groups, the argument of Case~3 applied to $Q$ and $J$ would give a nontrivial tensor power preserved by $Q$ and hence by $G_0$. Thus $J/Z$ is nonabelian simple. By Lemma~\ref{simple-projective-quotient}, $Q/Z$ is almost simple with socle $J/Z$.

\smallskip
\noindent\textit{Comparison of the socles.}
Since $G_0$ and $Q$ are $3$-equivalent on $V$ and $|T|>24!$, Lemma~\ref{semilinear-socles} gives
\[
 J/Z=\soc(Q/Z)=\soc(G_0/Z)=T=L/Z.
\]
Hence $J=L$, so $Q$ normalizes $L$.

\smallskip
\noindent\textit{Construction of the normalizer.}
Since $\mu(Q)=\mu(G_0)=\langle\mu(C)\rangle$ and $C$ normalizes $L$, we have
\[
 Q\leq N:=N_{\GaL(V)}(L)\cap\mu^{-1}(\mu(G_0))
       =\langle N_{\GL(V)}(L),C\rangle.
\]
By~\cite[Theorem~B]{AG1984}, we can find $x,y\in L$ by enumeration such that $T=\langle xZ,yZ\rangle$. If $z$ generates $Z$, then $L=\langle x,y,z\rangle$. Since $Z(L)=Z$ by Schur's lemma, testing the $|L|^2$ possible images of $(x,y)$ with $z$ fixed gives all automorphisms of $L$ fixing its center pointwise. By~\eqref{080125a} and Theorem~\ref{271124a}, we can therefore list $N_{\GL(V)}(L)$ in time $\poly(n^d)$. Multiplying its elements by $C^j$ for $0\leq j<|\mu(G_0)|$ lists $N^*=N$ within the same time bound.

\medskip
We summarize the construction of $N^*$ in the following algorithm. Its five steps correspond to Cases~1--5 above.
\begin{center}
\textbf{Algorithm for finding $N^*$}
\end{center}

\noindent\textbf{Step 1.} If $a\leq a_0$, where $a_0$ is the constant from Lemma~\ref{080126c}, take $N^*=\GaL(V)$ and stop.\medskip

\noindent\textbf{Step 2.} If $G_0$ has a regular orbit on $V$, take $N^*=G_0$ and stop.\medskip

\noindent\textbf{Step 3.} If $L/Z$ is a product of at least two nonabelian simple factors, find the tensor decomposition defined by these factors, take its full stabilizer~\eqref{210526a} as $N^*$ and stop.\medskip

\noindent\textbf{Step 4.} Using at most four generators of $G_0$, test whether it preserves a nontrivial tensor power. If so, take the full stabilizer of this tensor power on $V$ as $N^*$ and stop.\medskip

\noindent\textbf{Step 5.} If $|L/Z|\leq24!$, take $N^*=\GaL(V)$. Otherwise take $N^*$ to be $N=\langle N_{\GL(V)}(L),C\rangle$.

\medskip
In every case the group obtained contains $\ov G_0$. The solvable case of $L$ is dealt with in Steps~1 and~2, and the case with several nonabelian simple factors is dealt with in Step~3. Thus $L/Z$ is nonabelian simple whenever Step~4 or Step~5 is reached. The group $N^*$ and its elements can be found in time $\poly(n^d)$.
\end{proof}

Returning to the notation of Section~\ref{260126a}, we obtain the following consequence of Theorems~\ref{140226b} and~\ref{150126b}.

\crllrl{affine-alternative}
Let $G=V\rtimes G_0$ be a nonsolvable primitive basic affine group in~$\fK_{n,d}$. In time $\poly(n^d)$ one can find a field $\mF$ normalized by $G_0$, construct the group
$$
H=V\rtimes H_0,\qquad H_0=G_0\mF^\times\leq\GaL(V),
$$
and find one of the following.
\nmrt
\tm{a} A nontrivial tensor decomposition $V=U\otimes_{\mF}W$ whose factors are preserved individually by $H_0$.

\tm{b} A subgroup $N^*\leq\GaL(V)$ containing $(H^{(4)})_0$, together with all its elements.
\enmrt
\ecrllr

\prf
Apply Theorem~\ref{140226b}. In case~{\rm(a)}, we obtain the required tensor decomposition. In case~{\rm(b)}, the groups $H$ and $L$ satisfy the hypotheses of Theorem~\ref{150126b}, which yields the required group $N^*$ and the list of its elements.
\eprf

\section{Proof of Theorem~\ref{080326a}}\label{s:main}

For fixed $k\geq4$, the following algorithm takes a generating set for $G\in\fK_{n,d}$ as input and returns a generating set for $\ov G=G^{(k)}$. By Remark~\ref{110425b}, we may assume that $d\geq25$. If $n=1$, take $G^{(k)}=G$ and stop.

\medskip\begin{center}
{\bf Algorithm for finding the $k$-closure}
\end{center}\medskip

\noindent {\bf Step 1.} {\bf If} $G$ is not primitive basic, {\bf then}
\nmrt
\item[{\bf 1.1}] find a $\star$-embedding of $G$ by Lemma~\ref{020325a}, using $\star=\times$ if $G$ is intransitive, $\star=\wr$ if $G$ is transitive imprimitive, and $\star=\uparrow$ otherwise. Let $K$ and $M$ be the induced groups described below;
\item[{\bf 1.2}] applying the algorithm recursively to the groups $K$ and $M$, find $\ov K=K^{(k)}$ and $\ov M=M^{(k)}$;
\item[{\bf 1.3}] find the relative $k$-closure of $G$ with respect to $\ov K\star\ov M$ by the Babai--Luks algorithm and stop.
\enmrt

\noindent {\bf Step 2.} {\bf If} $G$ is not affine, find $G^{(k)}$ by applying Lemma~\ref{290624d} and stop. {\bf If} $G$ is solvable, find $G^{(k)}$ by applying Theorem~\ref{080526a} and stop.\medskip

\noindent {\bf Step 3.} Identify $\Omega$ with the socle $V$ of $G$, and write $G=V\rtimes G_0$, where $G_0$ is the stabilizer of zero. Apply Corollary~\ref{affine-alternative} to find $\mF$, construct $H=V\rtimes H_0$ with $H_0=G_0\mF^\times$, and obtain either the tensor decomposition in~(a) or the list of elements of $N^*$ in~(b). Put $q=|\mF|$ and $p=\mathrm{char}(\mF)$.\medskip

\noindent {\bf Step 4.} In case~(b) of Step~3, put $X_0=N^*$. In case~(a), construct $X_0$ as follows.
\nmrt
\item[{\bf 4.1}] using the tensor decomposition $V=U\otimes_{\mF}W$, find the full projections $K_0=(H_0)_U$ and $M_0=(H_0)_W$, and put $K=U\rtimes K_0$ and $M=W\rtimes M_0$;
\item[{\bf 4.2}] applying the algorithm recursively to the groups $K$ and $M$, find $\ov K=K^{(k)}$ and $\ov M=M^{(k)}$;
\item[{\bf 4.3}] let $\ov K_0$ and $\ov M_0$ be the zero stabilizers of these two groups. Find the subgroup
\[
B=\{(x,y)\in\ov K_0\times\ov M_0:\mu_U(x)=\mu_W(y)\}
\]
and the group $X_0$ it induces on $V$.
\enmrt

\noindent {\bf Step 5.} Find the relative $(k-1)$-closure of $G_0$ with respect to $X_0$. In case~(a), use the Babai--Luks algorithm. In case~(b), retain those elements of $N^*$ that preserve each orbit of $G_0$ on $V^{k-1}$ and reduce the resulting list to a generating set of size polynomial in $n$. In both cases, return a generating set for
\[
V\rtimes\bigl(X_0\cap G_0^{(k-1)}\bigr).
\]

\medskip\noindent{\bf Validity of the recursive calls.}
The factors in Step~1 can be taken to be sections of $G$. For the direct product these are the restrictions to the two invariant sets. For the wreath products they are the group induced on the blocks or coordinates and the group induced by a block or coordinate stabilizer on one component. Identify the components by means of elements of $G$ taking a fixed component to each of the others. Such elements exist in the imprimitive case by transitivity and in the case of product action by primitivity, since a proper nonempty orbit on the coordinates would yield an invariant system of blocks. Thus these factors belong to the corresponding classes $\fK_{n_K,d}$ and $\fK_{n_M,d}$.

In case~(a) of Step~4, the projective images on the two factors are images of $H_0$, and the full projections are extensions of these images by cyclic scalar groups. Generators of the full projections are obtained from the actions of the generators of $H_0$ on the two factors together with generators of the scalar groups. Since $H_0=G_0\mF^\times$ and $\mF^\times$ is cyclic and normal in $H_0$, the group $H_0$ is $\alt(d)$-free. Thus adjoining the elementary abelian translation groups gives $K\in\fK_{|U|,d}$ and $M\in\fK_{|W|,d}$.

Each recursive call reduces the problem for a group of degree $n$ to the same problem for two groups of smaller degrees $n_K$ and $n_M$. In Step~1 the embedding is nontrivial, and the degree relations~\eqref{020325b} give $n_K+n_M\leq n$. In case~(a) of Step~4, let $b=\dim_{\mF}U$ and $c=\dim_{\mF}W$. Since $b,c\geq2$, we have $bc\geq b+c$. Therefore
\[
n_K+n_M=q^b+q^c\leq q^{b+c}\leq q^{bc}=n.
\]
Thus in both steps $n_K+n_M\leq n$, so the recursion terminates.

\medskip\noindent{\bf Correctness of the algorithm.}
We proceed by induction on $n$. The case $n=1$ is clear. By the induction hypothesis, the recursive calls in Steps~1 and~4 yield $\ov K=K^{(k)}$ and $\ov M=M^{(k)}$. By Corollary~\ref{cor:alt-free-closures}, the $k$-closures $\ov K$ and $\ov M$ are $\alt(d)$-free. Since this property is preserved by subgroups, quotients, and extensions, it also holds for $\ov K\star\ov M$ in Step~1 and for $X_0$ in case~(a) of Step~4. Thus the Babai--Luks algorithm applies in Step~1.3 and in case~(a) of Step~5.

In Step~1, \cite[Theorem~2.1]{PonomarenkoV2024} gives
\[
G^{(k)}\leq (K\star M)^{(k)}\leq \ov K\star\ov M,
\]
so the intersection in Step~1.3 is $G^{(k)}$. Lemma~\ref{290624d} and Theorem~\ref{080526a} show that Step~2 gives $G^{(k)}$.

Suppose that the algorithm reaches Step~3. Then $G$ is a nonsolvable primitive basic affine group, so Corollary~\ref{affine-alternative} applies. We claim that in both cases of Step~4,
\[
(G^{(k)})_0\leq (H^{(k)})_0\leq X_0\leq\GL_{\mF_p}(V).
\]
The first inclusion follows from $G\leq H$ by~\eqref{030626t}. In case~(a), Lemma~\ref{060125r} applied to $H$ shows that each element of $(H^{(k)})_0$ is induced by a pair in $\ov K_0\times\ov M_0$ with the same field automorphism on both factors. Such a pair belongs to $B$. In case~(b), we have $(H^{(k)})_0\leq(H^{(4)})_0\leq N^*=X_0$ since $k\geq4$. In both cases $X_0$ acts semilinearly over $\mF$ and hence linearly over $\mF_p$. It follows from Lemma~\ref{280425a} that
\[
X_0\cap G_0^{(k-1)}=(G^{(k)})_0,
\]
so Step~5 returns $G^{(k)}$.

\medskip\noindent{\bf Running time.}
Since $n_K+n_M\leq n$ at each branching, the sum of the degrees at the leaves of the recursion tree is at most $n$. Thus the tree has at most $n$ leaves and, since each internal node has two children, at most $2n-1$ nodes.

We estimate the work in a single call, excluding the recursive calls. A generating set for $\ov K\star\ov M$ can be constructed in polynomial time. To construct $B$, use the kernel of the homomorphism $(x,y)\mapsto\mu_U(x)\mu_W(y)^{-1}$ into the cyclic group $\aut(\mF)$. The homomorphism is given on generators, and its image has order at most $[\mF:\mF_p]$. Generators of its kernel and of the induced group $X_0$ can thus be constructed in polynomial time.

The Babai--Luks algorithm takes time $\poly(n^{kd})$ in Step~1.3 and $\poly(n^{(k-1)d})$ in case~(a) of Step~5. The remaining work in Steps~1 and~4 takes time $\poly(n^d)$. Step~2 takes time $\poly(n^{k+d})$ by Lemma~\ref{290624d} and Theorem~\ref{080526a}. By Corollary~\ref{affine-alternative}, Step~3 takes time $\poly(n^d)$.

In case~(b) of Step~5, the list of elements of $N^*$ has length $\poly(n^d)$. Computing the orbits of $G_0$ on $V^{k-1}$ and testing each listed element against these orbits takes total time $\poly(n^{k+d})$. Within this bound we can also reduce the list of retained elements by adding an element to the generating set only if it lies outside the subgroup generated so far. Each addition at least doubles the order of this subgroup, so at most $\log_2(n!)$ generators are needed.

Thus the total running time is $\poly(n^{kd})$, which is $\poly(n^d)$ for fixed $k$.

\section{Acknowledgements}\label{s:acknowledgements}

The authors thank Saveliy Skresanov for his suggestions, in particular for the idea of the proof of Theorem~\ref{271124a}, and for reading the first draft of the paper.

A.\,V.\,Vasil'ev acknowledges the support of the Russian Science Foundation, project no.~24-11-00127, https://rscf.ru/en/project/24-11-00127/.

\medskip
\noindent\textbf{Use of generative AI.}
During the final stages of preparing the manuscript,
the authors used OpenAI's ChatGPT (GPT-6.2 Sol and
GPT-6.3 Astra) to assist in revising the manuscript,
improving the exposition, and identifying and filling
gaps in the proofs.
The authors take full responsibility for the content
of this paper.

\appendix
\section{Regular orbits and socles of semilinear groups}\label{app:PSV2024}

In this appendix we prove two results on semilinear groups (Lemmas~\ref{080126c} and~\ref{semilinear-socles}) used in the proof of Theorem~\ref{150126b}. They also enable us to fill two gaps in the proof of~\cite[Theorem~1.1]{PSV2024}, restated here as Theorem~\ref{thm:complete-classes}. We use its consequence, Corollary~\ref{cor:alt-free-closures}, in Section~\ref{s:main}.

In the $\C_6$ case, the proof of~\cite[Proposition~4.2]{PSV2024} uses bounds on the number of conjugates of an element needed to generate an almost simple group. In the orthogonal case, however, these bounds guarantee only that the subgroup generated by the conjugates contains the socle. We give a shorter proof by showing that, in sufficiently large dimension, the full semilinear normalizer has a regular orbit on the vector space. In the $\C_9$ case, \cite[Proposition~4.3]{PSV2024} is false as stated. We give a counterexample and prove a version for semilinear groups in which we factor out the scalar subgroup.

\subsection{The class \texorpdfstring{$\C_6$}{C6}}

\lmml{080126c}
Let $V=V(a,q)$, let $Z=\mF_q^\times$, and let $F\leq\GL(V)$ be absolutely irreducible with $Z<F$ and $F/Z$ elementary abelian. Set $a_0=4095$. If $a>a_0$, then $N_{\GaL(V)}(F)$ has a regular orbit on $V$.
\elmm

\prf
Set $N=N_{\GaL(V)}(F)$ and $N_0=N\cap\GL(V)$. Every element of $N$ centralizing~$F$ centralizes $Z$ and hence is $\mF_q$-linear. Thus $C_N(F)=Z$ by Schur's lemma, and in particular $Z(F)=Z$.

Let $r$ be the prime dividing $|F/Z|$. The commutator pairing on $F/Z$ takes values in $Z[r]=\{\lambda\in Z:\lambda^r=1\}$ and is nondegenerate since $Z(F)=Z$. Hence $r$ divides $q-1$ and $|F/Z|=r^{2b}$ for some $b\geq1$. Representatives of the cosets of $Z$ in $F$ are eigenvectors for the conjugation action of $F$ on $\operatorname{End}_{\mF_q}(V)$ with distinct characters by nondegeneracy. They are therefore linearly independent, so $r^{2b}\leq a^2$.

Since $N_0$ centralizes $Z$, the action of each of its elements on $F$ by conjugation is determined by the images of representatives of a basis of $F/Z$. The kernel of this action is $Z$. Writing $p=\Char(\mF_q)$, we obtain
\[
 |N|\leq (q-1)[\mF_q:\mF_p]\,|F|^{2b}<q^{4b^2+2b+2},
\]
since $|F|=(q-1)r^{2b}$ and both $r$ and $[\mF_q:\mF_p]$ are less than $q$. Put $t=\lfloor\log_2 a\rfloor$. Then $b\leq t$ and $t\geq12$, so
\[
 4b^2+2b+2\leq(2t+1)^2<2^{t-2}\leq a/4.
\]
The strict inequality holds at $t=12$ and persists since $(2t+1)^2$ grows by a factor less than two at each step. Thus $|N|<|V|^{1/4}$.

For $g,x\in N$, the fixed spaces $C_V(g)$ and $C_V(g^x)$ have the same dimension over $\mF_p$, and their intersection lies in $C_V([g,x])$. The dimension formula for their sum gives
\[
 |C_V(g)|^2\leq |V|\cdot |C_V([g,x])|.
\]
If $g\in F\setminus Z$, choose $x\in F$ with $1\neq[g,x]\in Z$. Since a nonidentity scalar fixes only zero, we obtain $|C_V(g)|\leq |V|^{1/2}$. This bound holds for all $1\neq g\in F$. Now let $g\in N\setminus Z$. Since $C_N(F)=Z$, there exists $x\in F$ with $1\neq[g,x]\in F$. Applying the same inequality again gives $|C_V(g)|\leq |V|^{3/4}$. Thus the number of vectors fixed by some nonidentity element of $N$ is at most $(|N|-1)|V|^{3/4}<|V|$, as required.
\eprf

We now use Lemma~\ref{080126c} to give an alternative proof of~\cite[Proposition~4.2]{PSV2024}, thereby completing the $\C_6$ case in the proof of~\cite[Theorem~1.1]{PSV2024}.

In the notation of~\cite[Section~4.1]{PSV2024}, let $G=V\rtimes G_0$ with $G_0\in\C_6$ and put $H=G^{(4)}$. By Lemmas~\ref{280425a} and~\ref{280425b},
\[
 G_0\leq H_0=G_0^{(3)}\cap\GaL_a(q)\leq G_0^{(2)}\cap\GaL_a(q).
\]
By Theorem~\ref{080126a}{\rm(i)}, the last group belongs to $\C_6$. Thus $G_0$ and $H_0$ normalize a common absolutely irreducible $r$-subgroup $R$ of symplectic type. We have $a=r^m$ and $R/Z(R)$ is elementary abelian of order $r^{2m}$~\cite[Section~4.6]{KL1990}. Put $Z=\mF_q^\times$, $F=ZR$, $N=N_{\GaL(V)}(F)$ and $N_0=N\cap\GL(V)$. Then $G_0\leq H_0\leq N$ and $F/Z\simeq R/Z(R)$.

If $m\geq12$, then $a\geq4096$, so $N$ has a regular orbit on $V$ by Lemma~\ref{080126c}. Hence $G_0$ has a regular orbit on $V$ and $G$ has a base of size at most two. Thus $G=G^{(3)}=H$ by Lemma~\ref{090126b}.

Suppose now that $m\leq11$. We show that $H$ is $\alt(25)$-free. The kernel of the action of $N_0$ on $F/Z$ is $F$. Indeed, an element $g$ of this kernel induces the homomorphism $xZ\mapsto[x,g]$ from $F/Z$ to $Z[r]$. By the nondegenerate commutator pairing, the same homomorphism is induced by an element $f\in F$. Then $gf^{-1}$ centralizes $F$ and is scalar by Schur's lemma. Conversely, $F$ lies in the kernel because $F/Z$ is abelian.

Thus $N_0/F$ embeds in $\GL_{2m}(r)$ and is $\alt(25)$-free by~\cite[Proposition~2.7]{PSV2024}, since $2m\leq22$. As $F$ is solvable and $N/N_0$ is cyclic, $N$ is also $\alt(25)$-free. The same holds for $H=V\rtimes H_0$ and hence for $G\leq H$.

\subsection{The class \texorpdfstring{$\C_9$}{C9}}

Proposition~4.3 of~\cite{PSV2024} does not hold for arbitrary permutation groups. In their actions on the projective line of size $30$, the groups $\PGL_2(29)$ and $\sym(30)$ are $3$-transitive and hence $3$-equivalent. Both centers are trivial, and their socles are $\PSL_2(29)$ and $\alt(30)$, respectively. Clearly, $\alt(30)$ does not embed in $\alt(24)$.

The following semilinear version suffices for the $\C_9$ case.

\lmml{semilinear-socles}
Let $V=V(a,q)$ with $a\geq2$, and let $Z=\mF_q^\times\leq P\leq Q\leq\GaL(V)$. Suppose that $P$ and $Q$ are $3$-equivalent on $V$ and that $P/Z$ and $Q/Z$ are almost simple. Then $\soc(P/Z)=\soc(Q/Z)$ or both socles embed in $\alt(24)$.
\elmm

\prf
Write $\ov P=P/Z$, $\ov Q=Q/Z$, $T=\soc(\ov P)$, and $T'=\soc(\ov Q)$. The groups $\ov P$ and $\ov Q$ act faithfully on the set $\mathbb P(V)$ of $\mF_q$-lines and are $3$-equivalent there. Also $T\le T'$ since $T$ is perfect and $\ov Q/T'$ is solvable by the validity of Schreier's conjecture.

Choose a common orbit on which $T$ acts nontrivially. Both actions on it are faithful, since any nontrivial normal subgroup of either group contains its socle. If the action is imprimitive, take a nontrivial block system, common to both groups since the groups are $2$-equivalent. The actions on the blocks are again $3$-equivalent. If $T$ acts nontrivially on the blocks, replace the two groups by their faithful actions on the blocks. Otherwise the smaller group induces a solvable group on the blocks, so the larger group does so as well by~\cite[Theorem~1.1]{BPVV2021}. Both block stabilizers then contain the respective socles. Their induced actions on a block are faithful and $3$-equivalent. Each socle acts nontrivially on that block by normality and transitivity, and a transformation taking a point of the block to another point of the same block stabilizes the block. The degree decreases in either reduction. We thus obtain two $3$-equivalent primitive groups, one contained in the other, of common degree $s$ with socles $T,T'$.

Suppose that $T\ne T'$. If $s\leq24$, both socles embed in $\alt(24)$, since they are nonabelian simple and act faithfully on $s$ points. Suppose that $s>24$. By~\cite[Theorem~2]{LPS1988}, the primitive groups are $3$-transitive. Indeed, otherwise the $3$-closure of the smaller primitive group would normalize $T$. The larger primitive group lies in this closure, so $T$ would be a nontrivial normal subgroup of it and hence contain $T'$, contrary to $T<T'$. The list of $3$-transitive groups~\cite[Table~7.4]{CB} therefore gives
\[
 T\simeq\PSL_2(u),\qquad T'\simeq\alt(s),\qquad s=u+1
\]
for a prime power $u$. If the smaller group had socle $\alt(s)$ in its natural action, both socles would coincide. The same would hold if both socles were isomorphic to $\PSL_2(u)$, by the inclusion $T\leq T'$.

We now use the action of the original projective groups. Since $T'$ is perfect, it has trivial field image and lies in $\PGL(V)$. Choose $\ell=3$ if $p=\Char(\mF_q)\ne3$, and $\ell=5$ otherwise. Put $m=\lfloor s/\ell\rfloor\geq5$ and let $c_1,\ldots,c_m$ be disjoint $\ell$-cycles in $T'\simeq\alt(s)$, generating a subgroup $E\simeq C_\ell^m$.

Let $\widetilde E$ be the full preimage of $E$ in $\GL(V)$. We claim that $\widetilde E$ is abelian. Fix a lift $x$ of $c_i$. Since $Z$ is central in $\GL(V)$, the map $yZ\mapsto[x,y]$ is a well-defined homomorphism from
\[
 C_{T'}(c_i)=\langle c_i\rangle\times\alt(s-\ell)
\]
to $Z$. It is trivial on the first factor and also on the second, since the latter is perfect. Thus $x$ commutes with every lift of each $c_j$, proving the claim.

We next show that $E$ has a regular orbit on $\mathbb P(V)$. Since $|\widetilde E|=(q-1)\ell^m$ is prime to $p$, we can write $V$ as a direct sum of irreducible $\mF_q\widetilde E$-modules. Choose $v\in V$ with a nonzero component in each summand and put $\alpha=\langle v\rangle$. If $x\in\widetilde E$ fixes $\alpha$, then $v^x=\lambda v$ for some $\lambda\in\mF_q^\times$. The element $\lambda^{-1}x$ fixes each component of $v$ and commutes with $\widetilde E$, so its fixed space in each summand is a nonzero submodule. Hence $x=\lambda$ and $E_\alpha=1$.

Put $D=N_{T'}(E)$ and consider the triple
\[
 \tau=(\alpha,\alpha^{c_1},\alpha^{c_2}).
\]
For $g\in D$, we have $\tau^g=(\beta,\beta^x,\beta^y)$, where $\beta=\alpha^g$, $x=c_1^g$ and $y=c_2^g$. Since $E_\beta=1$, the triple determines the ordered pair $(x,y)$ uniquely. For each such pair, right multiplication of $g$ by elements of $E$ leaves the pair unchanged and gives $|E|$ distinct first entries.

By conjugation, $D$ induces all even permutations of the $m$ cycles and can invert any two of them while fixing the others. Indeed, the product of two reversals of disjoint $\ell$-cycles is even. Since $m\geq5$, the ordered pair $(x,y)$ can therefore be any $(c_i^{\pm1},c_j^{\pm1})$ with $i\ne j$, the signs being independent since we can also invert a third cycle. Thus $|\tau^D|\geq4\ell^m m(m-1)$.

On the other hand, $\tau^{\ov Q}=\tau^{\ov P}$ by $3$-equivalence. Writing $u=r_0^f$ for a prime $r_0$, we obtain
\[
 4\ell^m m(m-1)\leq|\tau^{\ov Q}|\leq|\ov P|
 \leq|\aut(\PSL_2(u))|=fu(u^2-1)<s^4/4,
\]
since $f\leq\log_2 u<s/4$. But
\[
 4\ell^m m(m-1)>(\ell(m+1))^4/4>s^4/4.
\]
Indeed, the first inequality holds for $(\ell,m)=(3,8)$ and $(5,5)$, the least possible values of $m$ for each $\ell$. As $m$ increases by one, the left side grows by a factor greater than $\ell$ and the middle term by a factor less than $\ell$. This contradiction completes the proof.
\eprf

We now complete the $\C_9$ case in the proof of~\cite[Theorem~1.1]{PSV2024}. In the notation of~\cite[Section~4.2]{PSV2024}, put $P=G_0$, $Q=(G^{(4)})_0$ and $Z=\mF_q^\times$. By the reduction in~\cite[Section~4]{PSV2024}, we have $Z\leq P$ and $P\in\C_9$. By Lemmas~\ref{280425a} and~\ref{280425b},
\[
 P\leq Q=P^{(3)}\cap\GaL_a(q)\leq P^{(2)}\cap\GaL_a(q).
\]
Thus $P$ and $Q$ are $3$-equivalent on $V$. Since $n=|V|>16$, the exception in Theorem~\ref{080126a}{\rm(ii)} does not arise, and the last group belongs to $\C_9$. Hence $Q$ also belongs to $\C_9$, since it contains $P$ and does not contain $\SL_a(q)$. Thus $P/Z$ and $Q/Z$ are almost simple.

We can therefore apply Lemma~\ref{semilinear-socles} to $P$ and $Q$. If the socles coincide, then $\soc(Q/Z)$ is a section of $G_0$. Otherwise $\soc(Q/Z)$ is $\alt(25)$-free.

\subsection{Closures in complete classes}

A class of groups is \emph{complete} if it is closed under taking subgroups, quotients, and extensions.

\thrml{thm:complete-classes}
Let $\mathcal{X}$ be a complete class containing all $\alt(25)$-free groups. For every permutation group $G\in\mathcal{X}$ and every $k\geq4$, we have $G^{(k)}\in\mathcal{X}$.
\ethrm

\prf
The reduction in~\cite[Section~4]{PSV2024} leaves the two affine cases $\C_6$ and $\C_9$ for $k=4$. In the $\C_6$ case, the argument above gives either $G^{(4)}=G$ or that $G^{(4)}$ is $\alt(25)$-free. In the $\C_9$ case, it gives $\soc(Q/Z)\in\mathcal{X}$, and the remaining factors of $G^{(4)}$ are solvable. Thus $G^{(4)}\in\mathcal{X}$ in both cases. For $k\geq4$ the result follows from $G^{(k)}\leq G^{(4)}$.
\eprf

Since the class of all $\alt(d)$-free groups is complete, the statement below is an immediate consequence of Theorem~\ref{thm:complete-classes}.

\crllrl{cor:alt-free-closures}
Let $G$ be an $\alt(d)$-free permutation group with $d\geq25$. Then $G^{(k)}$ is $\alt(d)$-free for every $k\geq4$.
\ecrllr

\bibliographystyle{amsplain}

\end{document}